\documentclass[reqno, 12pt]{amsart}
\usepackage{amsmath,amsxtra,amssymb,latexsym, amscd,amsthm}
\usepackage{graphicx}
\usepackage[utf8]{inputenc}
\usepackage[mathscr]{euscript}
\usepackage{mathrsfs}
\usepackage[english]{babel}
\usepackage{color}
\usepackage{enumerate}
\usepackage{graphicx} 
\usepackage[T1]{fontenc}
\usepackage[numbers,sort]{natbib}
\newtheorem*{MainTheorem}{Main Theorem}

\newtheorem {proposition}{Proposition}[section]
\newtheorem {lemma}{Lemma}[section]
\newtheorem {claim}{Claim}[section]

\newcommand{\R}{\mathbb{R}}
\newcommand{\D}{\mathcal{D}}

\def \Cref{\eqref}

\def\ar{a\kern-.370em\raise.16ex\hbox{\char95\kern-0.53ex\char'47}\kern.05em}
\def\ees{{\accent"5E e}\kern-.385em\raise.2ex\hbox{\char'23}\kern-.08em}
\def\eex{{\accent"5E e}\kern-.470em\raise.3ex\hbox{\char'176}}
\def\AR{A\kern-.46em\raise.80ex\hbox{\char95\kern-0.53ex\char'47}\kern.13em}
\def\EES{{\accent"5E E}\kern-.5em\raise.8ex\hbox{\char'23 }}
\def\EEX{{\accent"5E E}\kern-.60em\raise.9ex\hbox{\char'176}\kern.1em}
\def\ow{o\kern-.42em\raise.82ex\hbox{
		\vrule width .12em height .0ex depth .075ex \kern-0.16em \char'56}\kern-.07em}
\def\OW{o\kern-.460em\raise1.36ex\hbox{
		\vrule width .13em height .0ex depth .075ex \kern-0.16em
		\char'56}\kern-.07em}
\def\UW{U\kern-.42em\raise1.36ex\hbox{
		\vrule width .13em height .0ex depth .075ex \kern-0.16em \char'56}\kern-.07em}
\def\DD{D\kern-.7em\raise0.4ex\hbox{\char '55}\kern.33em}

\title[An extension of the Frank--Wolfe theorem]{An extension of the Frank--Wolfe theorem}

\author{Jae Hyoung Lee}
\address[Jae Hyoung Lee]{Department of Applied Mathematics, Pukyong National University, Busan 48513, Republic of Korea}
\email{mc7558@pknu.ac.kr; mc7558@naver.com}

\author{Xinxin Li$^*$}
\address[Xinxin Li]{School of Mathematics, Jilin University, Jilin Province, China}
\email{xinxinli@jlu.edu.cn}

\author[Ti\'{\^{e}}n-S\OW n Ph\d{a}m]{Ti\'{\^{e}}n-S\OW n Ph\d{a}m}
\address[Ti\'{\^{e}}n-S\ow n Ph\d{a}m]{Department of Mathematics, Dalat University, 1 Phu Dong Thien Vuong, Dalat, Vietnam}
\email{sonpt@dlu.edu.vn}

\date{}


\thanks{$^*$Corresponding author.}

\begin{document}
	
	\begin{abstract}
		We prove a conjecture posed by Belousov and Klatte in 2002 by showing that the optimal value of the problem
		$$\textrm{ minimize }  q(x) \textrm{ subject to } x \in P \textrm{ and } g(x) \le 0$$
		(assumed to be finite) is attained, where $P \subseteq \R^n$ is a polyhedron, $g\colon \R^n\to \R$ is a convex polynomial, and $q\colon\R^n\to \R$ is a quadratic polynomial.
	\end{abstract}
	
	\maketitle
	
	\section{Introduction}
	
	The classical Frank--Wolfe existence theorem states that a quadratic polynomial bounded below on a nonempty polyhedron attains its infimum; see \cite{FrankWolfe1956, BlumOettli1972, Eaves1971}. For further developments and extensions of this result, see, e.g.,
	 \cite{AndronovBelousovShironin1982,
			BertsekasTseng2007,
			DinhHaPham2014,
			Klatte2019,
			MartinezLegazNollSosa2019,
			Pham2019,Terlaky1985}
	and the references therein. A natural question is to what extent linear constraints can be replaced by convex constraints.
	Luo and Zhang proved that attainment still holds with one convex quadratic inequality together with linear constraints. They also gave examples showing that attainment may fail with two or more convex quadratic inequalities; see \cite{LuoZhang1999}. 
	Belousov and Klatte conjectured that attainment still holds when at most one inequality constraint is nonlinear and defined by a convex polynomial; see \cite[p.~48]{BelousovKlatte2002}. The following theorem confirms their conjecture.
	
	\begin{MainTheorem}
		Let $P\subseteq \R^n$ be a polyhedron, let $g\colon\R^n\to\R$ be a convex polynomial, and let $q\colon\R^n\to\R$ be a quadratic polynomial. Then the optimal value of the problem
		\begin{equation}\label{eq:original-problem}\tag{P}
			\textrm{ minimize } \ q(x) \quad \textrm{ subject to } \quad x \in P \quad \textrm{ and } \quad g(x) \le 0
		\end{equation}
		(assumed to be finite) is attained.
	\end{MainTheorem}
	
	The polynomial assumption on $g$ in the Main
		Theorem cannot, in general, be dropped, even if
		$g$ is a real analytic semialgebraic\footnote{A function is said to be {\em semialgebraic}
			if its graph is a semialgebraic set
			(a subset of Euclidean space defined by finite unions
			and intersections of polynomial equations and
			inequalities).} convex function.
		Indeed, consider problem~\eqref{eq:original-problem}
		with $P=\R^2$ and
		\[
		q(x)=x_2-x_1^2
		\quad \textrm{ and } \quad
		g(x)=x_1^2+\sqrt{1+x_1^2}-x_1-x_2,
		\]
		where $x=(x_1,x_2)$.
		Clearly, $g$ is convex, real analytic, and
		semialgebraic. For every feasible point $x$,
		we have
		\[
		q(x)\ge \sqrt{1+x_1^2}-x_1
		=\frac{1}{\sqrt{1+x_1^2}+x_1}>0.
		\]
		On the other hand, the feasible sequence
		\[
		x^k=(k,k^2+\sqrt{1+k^2}-k)
		\]
		satisfies $q(x^k)\to0$ as $k\to+\infty$.
		Hence, the optimal value is zero but is not attained.

		Many extensions of the Frank--Wolfe theorem require
		additional assumptions on the asymptotic geometry
		of the feasible set or on the polynomials involved;
		see, e.g., \cite{BertsekasTseng2007, DinhHaPham2014,
			MartinezLegazNollSosa2019, Pham2019, NghiTam2025}.
		Such assumptions need not hold for
		problem~\eqref{eq:original-problem}.
		A particular difficulty in extending the result of
		Luo and Zhang arises from the behavior of higher-degree
		convex constraint polynomials at infinity.
		While the nonlinear growth of a convex quadratic
		polynomial is always quadratic, a convex polynomial
		of higher degree may exhibit nonlinear growth of
		different orders in different directions.
		This makes the analysis of minimizing sequences
		on unbounded feasible sets more delicate,
		especially when the quadratic objective function
		is nonconvex.

Our proof is based on a careful analysis of the
		structure of convex polynomials.
	For a convex polynomial $g$ of degree at least two, an orthogonal decomposition $\R^n = U \oplus V$ yields a representation
	\begin{equation*}
		g(u+v)=h(u)+\langle a,v\rangle \quad \textrm{ for } u \in U \textrm{ and } v \in V,
	\end{equation*}
	with $h \colon U \to \R$ being a convex coercive polynomial and $a \in V$, see Lemma~\ref{lem:dec}. The proof then separates the cases $a=0$ and $a\ne0$.
	If $a=0$, the problem reduces to the compact-base model~\eqref{eq:P1}, whose attainment follows from an auxiliary result on parametric quadratic programs.
	If $a\ne0$, a change of variables transforms the problem into the epigraph-type model~\eqref{eq:epi1}.
	We first establish attainment for the simpler model~\eqref{Problem32}, whose polyhedral constraints involve only $u$. This is the main technical step.
	We then extend the result to \eqref{eq:side}, allowing polyhedral constraints on $(u,t)$, and finally to the full model~\eqref{eq:epi1}, which includes an additional variable $w$.
	The last extension relies on an auxiliary attainment lemma for parametric quadratic programs.
	This approach is complementary to geometric studies
	of the attainment of quadratic functions over convex
	sets and their asymptotic structure; see, for example,
	\cite{MartinezNollSosa2018, Perold1980}; see also
		\cite{Borwein2009} for related results on the
		stability of closedness of linear images of convex
		cones, \cite{DinhPham2021} for convex sets,
		and \cite{DinhJelonekPham2022} for semialgebraic sets
		under continuous semialgebraic mappings.

	The organization of this paper is as follows.
	In Section~\ref{sec:struct}, some properties of convex polynomials are presented.
	In Section~\ref{sec:param}, two auxiliary attainment lemmas for parametric quadratic programs are provided.
	In Section~\ref{sec:proof}, the main theorem will be proved.
	
	Finishing this section, let us recall some notation and terminology.
	We will adopt the convention that $\inf \emptyset = \infty$ and $\sup \emptyset = -\infty.$
	
	All spaces considered below are finite-dimensional Euclidean spaces. For such a space $E$, we denote its inner product and norm by
	$\langle\cdot,\cdot\rangle$ and $\|\cdot\|$, respectively. For a set $P \subseteq E,$ we write $\operatorname{dist}(x, P) := \inf_{y\in P}\|x - y\|.$
	If $L\subseteq E$ is a linear subspace, then $L^\perp$ denotes its
	orthogonal complement and
	$E=L\oplus L^\perp$
	denotes the corresponding orthogonal decomposition.
	
	For a set $S\subseteq E\times Y$, we use
	\[
	\mathrm{proj}_E S:=\{e\in E:\text{ there exists }y\in Y
	\text{ such that }(e,y)\in S\}
	\]
	for its coordinate projection onto $E.$  A \emph{polyhedron} is an intersection of a finite family of closed half-spaces or hyperplanes, or equivalently, can be specified by finitely many linear constraints. 
	
	A quadratic polynomial on $E$ is a function of the form
	\[
	q(x)
	=
	\frac12\langle H x, x\rangle + \langle a, x\rangle + c,
	\]
	where $H\colon E\to E$ is a self-adjoint linear mapping, $a \in E,$ and $c \in \R.$
	A function $h\colon E\to\R$ is called \emph{coercive} if $h(x)\to+\infty$ as $\|x\|\to+\infty.$ For a polynomial $h\colon\R^n\to\R$, a point $x\in\R^n$, and a vector $d\in\R^n$, we denote by $\deg_t h(x+td)$ the degree, with respect to $t$, of the one-variable polynomial
	$\R\to\R,\; t\mapsto h(x+td).$ Throughout this paper, the degree of the zero polynomial is defined to be zero.
	For an integer $m\ge0$, define
	\[
	\D_m(h)
	:=
	\left\{
	d\in\R^n:
	\deg_t h(x+td)\le m
	\text{ for every }x\in\R^n
	\right\}.
	\]

	\section{Some properties of convex polynomials} \label{sec:struct}
	
	This section presents several properties of convex polynomials which will be used in the proof of the main theorem.
	
	\subsection{Directional degree and low-degree directions}
	
	\begin{lemma} \label{lem:ray}
		Let $h\colon\R^n\to\R$ be a convex polynomial and let $d$ be a nonzero vector in $\R^n$.
		Then the degree of the one-variable polynomial
		$\R\to\R,\; t\mapsto h(x+td),$
		is independent of $x$.  In particular, if $\deg_t h(x_0+td)\le1$ for some $x_0\in\R^n$, then there exists a constant $c \in \R$ such that for all $x\in\R^n$ and $t\in\R$,
		\[
		h(x+td)=h(x)+c\, t.
		\]
	\end{lemma}
	\begin{proof}
		The assertions follow immediately from \cite[Lemma~1]{BelousovKlatte2002}.
	\end{proof}
	
	\begin{lemma} \label{lem:dspace}
		Let $h\colon\R^n\to\R$ be a convex polynomial and let $m\ge1$ be an
		integer. Then $\D_m(h)$  is a linear subspace of $\R^n$. Moreover, for every
		$x\in\R^n$, the polynomial
		$\D_m(h)\to\R,\; v\mapsto h(x+v),$
		has degree at most $m$.
	\end{lemma}
	
	\begin{proof}
		It is immediate that $\D_m(h)$ is closed under scalar multiplication.
		Let $d_1,d_2\in\D_m(h)$.
		For every $x\in\R^n$, the convexity of $h$ gives
		\[
		h\bigl(x+t(d_1+d_2)\bigr) \le \frac12 h(x+2td_1)+\frac12 h(x+2td_2) = O(1+|t|^m).
		\]
		On the other hand, the convexity of $h$ gives
		$$h(x+t(d_1+d_2))\ge h(x)+t\langle\nabla h(x),d_1+d_2\rangle.$$
		Since $m\ge1$, these two bounds imply that
		$$|h(x+t(d_1+d_2))|=O(1+|t|^m).$$
		Consequently, the degree of the polynomial
		$\R\to\R,\; t\mapsto h\bigl(x+t(d_1+d_2)\bigr),$
		is at most $m.$ Since $x$ is arbitrary, $d_1+d_2\in\D_m(h)$. Thus, $\D_m(h)$ is a linear subspace of $\R^n$.
		
		Fix any $x\in\R^n$ and assume that the polynomial $h_x\colon \D_m(h)\to\R,\; v\mapsto h(x+v),$ had degree $k>m$. Its highest homogeneous component
		$(h_x)_k$ would then be nonzero, so there would exist
		$e\in\D_m(h)$ such that $(h_x)_k(e)\ne0$. It follows that
		$t\mapsto h_x(te)=h(x+te)$
		would have degree $k>m$, contrary to $e\in\D_m(h)$. Hence 
		$\deg h_x\le m$, as required.
	\end{proof}
	
	\begin{lemma} \label{lem:degdir}
		Let $h\colon\R^n\to\R$ be a convex polynomial bounded below, let
		$m\ge1$ be an integer, and let $\{x_k\}\subset\R^n$ satisfy
		$\|x_k\|\to+\infty$.
		Then the following statements hold.
		\begin{enumerate}[{\rm (i)}]
			\item If $h(x_k)=O(\|x_k\|^m)$ as $k \to +\infty,$ then $\D_m(h) \ne \{0\}.$
			
			\item If $h(x_k)=o(\|x_k\|^m)$ as $k \to +\infty,$ then $\D_{m - 1}(h) \ne \{0\}.$
		\end{enumerate}
	\end{lemma}
	
	\begin{proof}
		If $\deg h<m$, then both assertions are immediate. We may therefore assume that $\deg h\ge m$.
		Let $d_h:=\deg h$, and write
		$h=\sum_{j=0}^{d_h}h_j$
		in homogeneous components. Choose $d_h+1$ distinct numbers
		$\tau_0,\ldots,\tau_{d_h}\in[0,1]$. Since $h$ is bounded below,
		there exists $\underline h\in\R$ such that $h(x)\ge\underline h$ for all $x\in\R^n$.
		By convexity,
		\[
		\underline h
		\le
		h(\tau_i x_k)
		\le
		(1-\tau_i)h(0)+\tau_i h(x_k),
		\quad
		i=0,\ldots,d_h.
		\]
		It follows that
		\[
		h(\tau_i x_k)
		=
		\begin{cases}
			O(\|x_k\|^m) \text{ in case \textup{(i)}},\\[1mm]
			o(\|x_k\|^m) \text{ in case \textup{(ii)}}.
		\end{cases}
		\]
		By homogeneity, we can write
		\[
		h(\tau_i x_k)
		=
		\sum_{j=0}^{d_h}\tau_i^j h_j(x_k),
		\quad
		i=0,\ldots,d_h.
		\]
		Hence
		\[
		\begin{pmatrix}
			h(\tau_0x_k)\\
			\vdots\\
			h(\tau_{d_h}x_k)
		\end{pmatrix}
		=
		(\tau_i^j)_{i,j=0}^{d_h}
		\begin{pmatrix}
			h_0(x_k)\\
			\vdots\\
			h_{d_h}(x_k)
		\end{pmatrix}.
		\]
		The coefficient matrix $(\tau_i^j)_{i,j=0}^{d_h}$ is a fixed
		invertible Vandermonde matrix. Therefore, for $j=0,\ldots,d_h$, we have
		\[ 
		h_j(x_k)
		=
		\begin{cases}
			O(\|x_k\|^m) \text{ in case \textup{(i)}},\\[1mm]
			o(\|x_k\|^m) \text{ in case \textup{(ii)}}.
		\end{cases}
		\]
		
		After passing to a subsequence, assume that $\frac{x_k}{\|x_k\|}\to d$ with $\|d\|=1.$
		In case \textup{(i)}, we have for every $j>m$,
		\[
		h_j\left(\frac{x_k}{\|x_k\|}\right)
		=
		\frac{h_j(x_k)}{\|x_k\|^j}
		=
		O(\|x_k\|^{m-j})
		\to 0,
		\]
		and so $h_j(d)=0$. Hence  $t\mapsto h(td)$ has degree at
		most $m$.
		
		In case \textup{(ii)}, the same argument also applies to $j=m$ because we have
		\[
		h_m\left(\frac{x_k}{\|x_k\|}\right)
		=
		\frac{h_m(x_k)}{\|x_k\|^m}
		\to  0.
		\]
		Thus, $h_j(d)=0$ for every $j\ge m$, and $t\mapsto h(td)$ has degree
		at most $m-1$.
		
		By Lemma~\ref{lem:ray}, these degree bounds hold for every $x\in\R^n$: in case \textup{(i)}, $\deg_t h(x+td)\le m$, and in case \textup{(ii)}, $\deg_t h(x+td)\le m-1.$ The lemma is proven.
	\end{proof}
	
	\subsection{Growth and coercivity}
	
	\begin{lemma}[growth properties of convex polynomials]
		\label{lem:coerc}
		Let $h\colon\R^n\to\R$ be a convex polynomial. The following statements hold$:$
		\begin{enumerate}[{\rm(i)}]
			\item For every integer $m\ge1$,
			\[
			\D_m(h)=\{0\}
			\quad\Longleftrightarrow\quad
			\frac{h(x)}{\|x\|^m}\to+\infty
			\quad\text{as }\|x\|\to+\infty.
			\]
			\item $\D_1(h)=\{0\}$ if and only if $h$ is coercive. When these equivalences hold, there exist
			$\sigma>0$ and $M>0$ such that
			\[
			h(x)\ge\sigma\|x\|^2-M \quad \textrm{ for all } x \in \R^n,
			\]
			and
			\[
			\frac{\|\nabla h(x)\|}{h(x)}\to0
			\quad\text{as }\|x\|\to+\infty.
			\]
		\end{enumerate}
	\end{lemma}
	
	\begin{proof}
		If $n=0$, then both assertions are immediate: the directional subspaces are trivial, the conditions at infinity hold vacuously, and the quadratic lower bound holds for any $\sigma>0$ and sufficiently large $M>0$. We may therefore assume that $n\ge1$.
		
		(i) Fix an integer $m\ge1$. Suppose that $\D_m(h)=\{0\}$.
		We first show that $h$ is coercive. Otherwise, some nonempty
		sublevel set of $h$ would be unbounded. Since this set is closed
		and convex, it contains a ray $\{x_0+td:t\ge0\}$ with $d\ne0$.
		The convex polynomial $t\mapsto h(x_0+td)$ is bounded above on
		$[0,+\infty)$ and hence has degree at most one. By
		Lemma~\ref{lem:ray}, $d\in\D_1(h)\subseteq\D_m(h)$, a contradiction.
		Thus, $h$ is coercive, and so bounded below.
		
		If $h(x)/\|x\|^m$ does not tend to $+\infty$ as $\|x\|\to+\infty$,
		then there exists a sequence $\{x_k\}$ such that
		\[
		\|x_k\|\to+\infty \quad \textrm{ and } \quad h(x_k) = O(\|x_k\|^m).
		\]
		By Lemma~\ref{lem:degdir}(i), $\D_m(h)$ contains a nonzero vector, a contradiction.
		
		Conversely, suppose that
		$h(x)/\|x\|^m\to+\infty$ as $\|x\|\to+\infty.$ If $\D_m(h)$ contains a nonzero vector $d,$ then the polynomial
		$t\mapsto h(td)$ has degree at most $m,$ which yields $h(td)=O(t^m)$ as $t\to+\infty$, a contradiction.
		The desired equivalence is proved.
		
		(ii) Taking $m=1$, the equivalence just proved shows that $h$ is coercive.
		Conversely, if $h$ is coercive and $\D_1(h)$ contains a nonzero vector $d,$ then the polynomial $t \mapsto h(td)$ has degree at most one
		and hence cannot tend to $+\infty$ as $|t|\to+\infty,$ a contradiction. Thus, $\D_1(h)=\{0\}$ if and only if $h$ is coercive.
		
		Next, suppose that $\D_1(h) = \{0\}.$ We show that there exist $\sigma>0$ and $M>0$
		such that for every $x\in\R^n$,
		\[
		h(x)\ge\sigma\|x\|^2-M.
		\]
		Otherwise, for every $k\ge1$, there exists
		$x_k\in\R^n$ such that
		$h(x_k)<\frac1k\|x_k\|^2-k.$
		Since $h$ is bounded below, this forces $\|x_k\|\to+\infty$.
		Dividing the preceding inequality by $\|x_k\|^2$ and using
		the lower bound for $h$ yields
		$h(x_k)=o(\|x_k\|^2)$.
		By Lemma~\ref{lem:degdir}(ii), $\D_1(h)$ contains a nonzero vector, contradicting $\D_1(h) = \{0\}$.
		Therefore, the claimed quadratic lower bound holds.
		
		Finally, we prove the gradient estimate.
		For $s>0$, set
		$L_s:=\{x\in\R^n:h(x)\le s\}.$
		For all $s$ sufficiently large, the set $L_s$ is a nonempty convex body. By the multivariate Markov
		inequality (see \cite[Theorem~3.1]{Wilhelmsen1974}),
		there exists $C>0$, independent of $s$, such that
		\[
		\sup_{x\in L_s}\|\nabla h(x)\|
		\le
		\frac{C}{\operatorname{width}(L_s)}
		\sup_{x\in L_s}|h(x)|
		\le
		\frac{Cs}{\operatorname{width}(L_s)},
		\]
		where $\operatorname{width}(L_s)$ denotes the
		minimum width of $L_s$. The last inequality
		holds for all $s$ sufficiently large because
		$h$ is bounded below.
		
		On the other hand, we have
		\[
		\operatorname{width}(L_s)\to+\infty
		\quad\text{as }s\to+\infty,
		\]
		because for any $R > 0,$ the ball of radius $R$ around the origin $0 \in \R^n$ is contained in $L_s$ for all $s$ sufficiently large.
		
		Since $h(x)\to+\infty$ as $\|x\|\to+\infty$
		and $x\in L_{h(x)}$, we conclude that
		\[
		\frac{\|\nabla h(x)\|}{h(x)}
		\le
		\frac{C}{\operatorname{width}(L_{h(x)})}
		\to 0
		\quad\text{as }\|x\|\to+\infty.
		\]
		This completes the proof.
	\end{proof}

	\subsection{Structural decompositions}
	The next lemma shows that a convex polynomial can be decomposed into a coercive convex polynomial on a subspace and a linear function on its orthogonal complement. Related results can be found in \cite[Corollary~2.2 and Theorem~3.2]{Yang2009}.
	
	\begin{lemma}[decomposition of a convex polynomial] \label{lem:dec}
		Let $g\colon\R^n\to\R$ be a convex polynomial of degree at least two.
		Then there exist an orthogonal decomposition
		\[
		\R^n=U\oplus V,
		\]
		a convex coercive polynomial $h\colon U\to\R$ and a vector $a\in V$ such that for all $u\in U$ and $v\in V$,
		\[
		g(u+v)=h(u)+\langle a,v\rangle.
		\]
	\end{lemma}
	
	\begin{proof}
		By Lemma~\ref{lem:dspace} with $m=1$, $V:=\D_1(g)$ is a linear subspace of $\R^n$.
		Thus, we can write
		$\R^n=U\oplus V,$
		where $U:=V^\perp$.
		For each $v\in V$, Lemma~\ref{lem:ray} implies that there exists a constant $c \in\R$ such that for all $x\in\R^n$ and $t\in\R$,
		\[
		g(x+tv)=g(x)+c\, t,
		\]
		which yields $\langle\nabla g(x), v\rangle = c.$ Let
		$a$ be the projection of the vector $\nabla g(0)$ on the space $V.$
		Then, for every $u\in U$ and $v\in V$,
		\[
		g(u+v)-g(u)=\int_0^1\langle\nabla g(u+tv),v\rangle\,dt=\langle\nabla g(0),v\rangle=\langle a,v\rangle.
		\]
		Let $h$ be the restriction of $g$ to $U$. Then $h$ is a convex polynomial and satisfies
		\[
		g(u+v)=h(u)+\langle a,v\rangle.
		\]
		
		It remains to prove that $h$ is coercive.
		Suppose, to the contrary, that $h$ is not coercive.
		By Lemma~\ref{lem:coerc}(ii), $\D_1(h)$ contains a nonzero vector $d \in U.$ Since $h(td) = g(td),$ we have $\deg_t g(td)\le1.$
		In view of Lemma~\ref{lem:ray}, $\deg_t g(x+td)\le1$ for every $x\in\R^n$.
		By definition, $d\in\D_1(g)=V=U^\perp,$ and therefore $d = 0,$ a contradiction.
	\end{proof}
	
	We close this section by the following fact.
	\begin{lemma}[quadratic-direction decomposition] \label{lem:qdir}
		Let $h\colon\R^n\to\R$ be a convex coercive polynomial, $E := \D_2(h)$ and $Y := E^\perp.$ If  $E \ne \{0\},$ then there exist a positive definite self-adjoint linear mapping $H\colon E\to E$, an affine mapping $\mu\colon Y\to E$, and a convex polynomial $h_\perp\colon Y\to\R$ such that
		\begin{equation*}
			h(e+y) = \frac12\langle H(e-\mu(y)),e-\mu(y)\rangle+h_\perp(y) \quad \textrm{ for all } (e, y) \in E \times Y,
		\end{equation*}
		and
		\begin{equation*}
			\lim_{\|y\|\to+\infty} \frac{h_\perp(y)}{\|y\|^2} = +\infty.
		\end{equation*}
	\end{lemma}
	
	\begin{proof}
		By Lemma~\ref{lem:dspace}, $E$ is a linear subspace of $\R^n$ and for each $y\in Y,$ the polynomial 
		$$E\to\R, \quad e\mapsto h(e+y),$$ has degree at most two.  Since $h$ is convex coercive, the above polynomial must be coercive quadratic, and so has a unique minimizer $\mu_y.$ Moreover, we can write
		\[
		h(e+y) = \frac12\langle H_y(e-\mu_y),e-\mu_y\rangle + h_\perp(y),
		\]
		where $H_y\colon E\to E$ is a positive definite self-adjoint linear mapping and 
		$$h_\perp(y) := \min_{e\in E}h(e + y) = h(\mu_y + y).$$
		
		Put $R_y:=H_y^{-1}.$ Fix any $y_0, y_1\in Y$ and $\lambda\in(0,1)$, and set
		\[
		\bar y:=(1-\lambda)y_0+\lambda y_1,\quad
		\bar \mu:=(1-\lambda)\mu_{y_0}+\lambda\mu_{y_1},\quad
		M:=(1-\lambda)R_{y_0}+\lambda R_{y_1}.
		\]
		For arbitrary $\xi\in E$, applying the convexity of the function 
		$$E \times Y\to\R, \qquad (e,y)\mapsto h(e+y),$$ 
		at the points $(\mu_{y_i}+R_{y_i}\xi,y_i)$ for $i = 0, 1,$ yields
		\begin{equation}\label{eq:longineq}
			\frac12\langle H_{\bar y}(\bar \mu+M\xi-\mu_{\bar y}),
			\bar \mu+M\xi-\mu_{\bar y}\rangle+h_\perp(\bar y)
			\le \frac12\langle M\xi,\xi\rangle
			+(1-\lambda) h_\perp(y_0)+\lambda h_\perp(y_1).
		\end{equation}
		Comparing the quadratic terms in $\xi$ gives
		$MH_{\bar y}M\preceq M$. Since $M$ is positive definite,
		$H_{\bar y}\preceq M^{-1};$ equivalently, 
		\[
		R_{\bar y}\succeq(1-\lambda)R_{y_0}+\lambda R_{y_1}.
		\]
		Thus, for every $\xi\in E$, the function
		$Y\to\R,\; y\mapsto\langle R_y\xi,\xi\rangle,$ is concave and nonnegative, hence is constant. Fix any $y_* \in Y$ and let $H := H_{y_*}.$ Then, for all $\xi \in E$ and $y \in Y,$
		$$\langle H_y \xi, \xi \rangle = \langle H \xi, \xi \rangle.$$
		Now set $d:=\bar \mu-\mu_{\bar y}$. From \eqref{eq:longineq} we have for all $ \xi \in E$ that
		\[
		\langle d,\xi\rangle+\frac12\langle Hd,d\rangle
		+ h_\perp(\bar y)-(1-\lambda) h_\perp(y_0)-\lambda h_\perp(y_1)\le0.
		\]
		Since $\xi \in E$ was arbitrary, it follows easily that $d = 0,$ or equivalently,
		$$\mu_{\bar y}=(1-\lambda)\mu_{y_0}+\lambda\mu_{y_1},$$
		which yields that the corresponding $y \mapsto \mu(y):=\mu_y$ is affine. Since $h_\perp(y) = h(\mu(y) + y),$ the function $h_\perp$ is polynomial.
		Moreover, substituting $d=0$ into the
		preceding inequality gives
		$$h_\perp(\bar y)\le(1-\lambda) h_\perp(y_0)+\lambda h_\perp(y_1),$$
		so $h_\perp$ is convex. 
		
		If $Y=\{0\}$, the last claim holds vacuously,
			so we may assume that $Y\ne\{0\}$.
		It remains to prove the last claim, which is equivalent to having $\D_2(h_\perp) = \{0\}$ (by Lemma~\ref{lem:coerc}(i)).
		To this end, take any $d\in\D_2(h_\perp)\subseteq Y$.
		For every $x=e+y\in\R^n,$ we have
		\[
		h(x+td)=\frac12\langle H(e-\mu(y+td)),e-\mu(y+td)\rangle
		+h_\perp(y+td).
		\]
		The first term has degree at most two in $t$ because $\mu$ is affine, the second does so because $d\in\D_2(h_\perp)$.
		Thus, $d\in\D_2(h)=E$. Since also $d\in Y=E^\perp$, we obtain $d = 0,$ as required.
	\end{proof}
	
	\section{Parametric quadratic programs} \label{sec:param}
	
	We present two attainment lemmas for parametric quadratic programs that will be used in the next section.
	First, some auxiliary results are needed. For simplicity, KKT stands for the 	Karush--Kuhn--Tucker conditions.
	For each index set $I\subseteq \{1,\ldots,m\},$ put $I^c := \{1,\ldots,m\} \setminus I$ and let $\R_+^{|I|}$ be the set of all $(\lambda_i)_{i \in I} \in \R^{|I|}$ with $\lambda_i \ge 0$ for all $i \in I.$ The set of all $m \times n$ matrices is denoted as $\mathbb{R}^{m \times n}.$
	
	\begin{claim} \label{lem:act}
		Let $H \in \mathbb{R}^{n \times n}$ be symmetric, $B \in \mathbb{R}^{m \times n},$ $a \in \mathbb{R}^{n}, b \in \mathbb{R}^m,$ and $c \in \mathbb{R}.$ Assume that the optimal value of the quadratic program
		\begin{equation*}
			\textrm{ minimize } \ {q}(z):=\frac12\langle H z, z \rangle+\langle a, z \rangle+c \quad \textrm{ subject to } \quad Bz \le b
		\end{equation*}
		is finite. For each index set $I\subseteq \{1,\ldots,m\}$, define
		\[
		\operatorname{KKT}_I:=\left\{z\in\R^{n}:\exists\,\lambda_I\in\R_+^{|I|}\ \text{such that } Hz + a + B_I^\top \lambda_I=0,\ B_Iz=b_I,\ B_{I^c}z\le b_{I^c}\right\}.
		\]
		Let $\mathcal A$ be the collection of index sets $I$ such that $\operatorname{KKT}_I\ne\emptyset.$ Then $\mathcal A\neq\emptyset$, and for every $I\in\mathcal A,$ ${q}$ is constant, say $v_I,$ on $\operatorname{KKT}_I.$ Moreover, we have
		\[
		\inf\{{q}(z) : B z\le b\}=\min_{I\in\mathcal A} v_I.
		\]
	\end{claim}
	
	\begin{proof}
		By the classical Frank--Wolfe theorem \cite{FrankWolfe1956}, the quadratic program in question admits a global minimizer $z_*.$
		Let $I_* := \{i : (Bz_*)_i = b_i\}$ be the set of active constraints. Then the first-order optimality conditions ensure that $z_* \in \operatorname{KKT}_{I_*}$, which yields $I_* \in \mathcal A.$
		
		Take any $I\in\mathcal A.$ We will verify that ${q}$ is constant on $\operatorname{KKT}_I$. To this end, let $z_1,z_2\in\operatorname{KKT}_I$, and let $\lambda_I^1,\lambda_I^2\in\R_+^{|I|}$ be the corresponding Lagrange multipliers.
		Set
		$\Delta z:=z_2-z_1.$
		Subtracting the corresponding KKT systems gives
		\[
		B_I\Delta z=0, \quad H\Delta z+B_I^\top(\lambda_I^2-\lambda_I^1)=0.
		\]
		Hence
		\[
		\langle \Delta z, H\Delta z \rangle=0
		\]
		and
		\[
		\langle Hz_1 + a, \Delta z\rangle=-\langle\lambda_I^1,B_I\Delta z\rangle=0.
		\]
		Therefore,
		\[
		{q}(z_2) - {q}(z_1)=\langle Hz_1 + a,\Delta z\rangle+\frac12\langle \Delta z, H\Delta z \rangle=0.
		\]
		Thus, ${q}$ is constant on $\operatorname{KKT}_I.$ Let $v_I$ be this constant. Clearly, $v_I \ge {q}(z_*)$ with equality holding when $I = I_*.$ This 
		gives the last claim.
	\end{proof}
	
	\begin{claim}[parametric quadratic value functions] \label{prop:pval}
		Let $H \in \mathbb{R}^{n \times n}$ be symmetric, $B \in \mathbb{R}^{m \times n},$ and let ${a} \colon\R^s\to\R^{n}$ and $b\colon\R^s\to\R^m$ be affine mappings, ${c} \colon \R^s \to \R$ be a quadratic polynomial. For each $\theta\in\R^s,$ let $\phi(\theta)$ be the optimal value of the quadratic program
		\begin{eqnarray*}
			\textrm{ minimize } \ {q}(\theta, z) := \frac12\langle Hz, z\rangle  + \langle {a}(\theta),z\rangle + {c}(\theta)
			\quad \textrm{ subject to } Bz \le b(\theta).
		\end{eqnarray*}
		Then there are finitely many polyhedral sets $\Theta_\nu\subseteq\R^s$ and affine mappings $z_\nu\colon\Theta_\nu\to\R^{n}$ such that 
		$B z_\nu(\theta)  \le b(\theta)$ for all $\theta \in \Theta_\nu,$ and when $\phi(\theta)$ is finite, we have
		$$\phi(\theta) = \min_{\{\nu:\theta\in\Theta_\nu\}} {q}(\theta, z_\nu(\theta)).$$
	\end{claim}
	
	\begin{proof}
		For each index set $I\subseteq\{1,\ldots,m\},$ let $\Sigma_I$ be the set of all $(\theta,z,\lambda) \in \R^s\times \R^{n}\times\R^m$ satisfying the following constraints
		\begin{eqnarray*}
			&& Hz+{a}(\theta)+B^\top\lambda=0, \\
			&& B_Iz=b_I(\theta), \quad B_{I^c}z\le b_{I^c}(\theta), \quad \lambda_I\ge0, \quad \lambda_{I^c}=0.
		\end{eqnarray*}
		We may assume that $\Sigma_I\ne\emptyset$. Since $\Sigma_I$ is a polyhedron, its projection onto $\R^s$ is also a polyhedron.
		Applying \cite[Theorem~4.4]{FinzelLi2000} to the piecewise polyhedral multifunction
		$$\mathbb{R}^s \rightrightarrows \R^{n}\times\R^m, \quad \theta \mapsto \{(z, \lambda) : (\theta, z, \lambda) \in \Sigma_I\},$$
		we get finitely many polyhedral sets $\Theta_{I, \nu} \subseteq \R^s$ and affine mappings $z_{I, \nu} \colon \Theta_{I, \nu} \to \R^{n}$ and $\lambda_{I, \nu} \colon \Theta_{I, \nu} \to \R^{m}_+$ such that 
		$\mathrm{proj}_{\R^s} (\Sigma_I) = \cup_{\nu} \Theta_{I, \nu}$ and $(\theta, z_{I, \nu}(\theta), \lambda_{I, \nu}(\theta)) \in \Sigma_I$ for every $\theta \in \Theta_{I, \nu}.$ 
		
		Fix a parameter $\theta$ for which $\phi(\theta)$ is finite. By the Frank--Wolfe existence theorem, there exists a point $z_* \in \R^{n}$ 
		such that $B z_* \le b(\theta)$ and $\phi(\theta) = q(\theta, z_*).$ The first-order optimality conditions give us a Lagrange multiplier $\lambda_* \in \R^{m}_+$ and an index set $I_* \subseteq \{1, \ldots, m\}$ such that $(\theta, z_*, \lambda_*) \in \Sigma_{I_*}.$ Certainly $\theta \in \Theta_{I_*, \nu_*}$ for some index $\nu_*.$ In view of Claim~\ref{lem:act}, $\phi(\theta) = q(\theta, z_{I_*, \nu_*}(\theta)).$ Since $\phi(\theta) \le q(\theta, z_{I, \nu}(\theta))$ for all $I$ and $\nu$ such that $\theta\in\Theta_{I,\nu}$, the desired claim follows.
	\end{proof}
	
	We next present parametric attainment lemmas. Let us begin with the first one.
	
	\begin{lemma}\label{lem:pval-growth}
		Let $E$ and $Y$ be finite-dimensional Euclidean spaces, let $P\subseteq E\times Y$ be a nonempty polyhedron, let $q\colon E\times Y\to\R$ be a quadratic polynomial, and let ${h} \colon Y \to \R$ be continuous and satisfy 
		$$\lim_{\|y\|\to+\infty} \frac{{h}(y)}{\|y\|^2} = +\infty.$$
		If the function $E\times Y\to\R, \; (e,y)\mapsto q(e, y) + {h}(y),$ is bounded below on $P$, then it attains its infimum on $P.$
	\end{lemma}
	
	\begin{proof}
		If $Y=\{0\}$, then the conclusion follows from the classical Frank--Wolfe theorem, since $h(0)$ is constant.
		For each $y \in \mathrm{proj}_Y(P)$, our assumptions ensure that the value
		\[
		\inf_{e\in E}\{q(e,y):(e,y)\in P\}
		\]
		is finite. By Claim~\ref{prop:pval}, there exist finitely many polyhedral sets $\Theta_\nu\subseteq Y$ and affine mappings $e_\nu\colon\Theta_\nu\to E$ such that $\mathrm{proj}_Y(P) = \cup_{\nu} \Theta_\nu,$ $(e_\nu(y),y)\in P$ for every $y\in\Theta_\nu,$ and 
		\[
		\inf_{e\in E}\{q(e,y):(e,y)\in P\}=\min_{\{\nu:\,y\in\Theta_\nu\}}q(e_\nu(y), y)
		\]
		for every $y \in \mathrm{proj}_Y(P).$ Consequently,
		\begin{eqnarray} \label{PT14}
			\inf_{(e,y)\in P}\{q(e,y) + {h}(y)\}= \min_{\{\nu:\,\Theta_\nu\ne\emptyset\}} \inf_{y\in\Theta_\nu}\{q(e_\nu(y), y) + {h}(y)\}.
		\end{eqnarray}
		For every index $\nu$ such that $\Theta_\nu\ne\emptyset$, since $e_\nu$ is affine and $q$ is quadratic, there exists $C_\nu>0$ such that
		$q(e_\nu(y), y) \ge -C_\nu (1 + \|y\|^2)$ for all $y \in \Theta_\nu.$ This, together with the assumption on ${h},$ implies that
		$q(e_\nu(y), y) + {h}(y) \to +\infty$ as $\|y\|\to+\infty$ with $y \in \Theta_\nu.$ Hence the function
		$$\Theta_\nu \to \mathbb{R}, \quad y \mapsto q(e_\nu(y), y) + {h}(y),$$ 
		is coercive and so attains its infimum on $\Theta_\nu.$ Since the number of polyhedral sets $\Theta_\nu$ is finite, the desired claim follows directly from the equality~\eqref{PT14}.
	\end{proof}
	
	\begin{lemma}\label{lem:pval-lift}
		Let $C \subseteq \R^r$ have the following property: for every
		polyhedron $\Theta\subseteq\R^r$ and every quadratic polynomial
		${f} \colon\R^r\to\R$, if $C\cap\Theta$ is nonempty and ${f}$ is bounded
		below on $C\cap\Theta$, then ${f}$ attains its infimum there.
		
		Let $P\subseteq\R^r\times\R^s$ be a polyhedron and let
		$q\colon\R^r\times\R^s\to\R$ be a quadratic polynomial. Then the optimal value of the problem
		$$\textrm{ minimize } \ q(u, v) \quad \textrm{ subject to } \quad (u, v) \in P \quad \textrm{and\quad} u \in C$$
		(assumed to be finite) is attained.
	\end{lemma}
	
	\begin{proof}
		If $s=0$, the desired claim follows directly from the assumption on $C$.
		For each $u \in \mathrm{proj}_{\R^r}(P),$ set
		$$\phi(u):= \inf_{v\in\R^s}\{q(u, v) : (u, v)\in P\}.$$
		Then $\phi(u)$ is finite for every $u \in C\cap \mathrm{proj}_{\R^r}(P)$ because the optimal value of the problem in question is finite. By Claim~\ref{prop:pval}, there exist finitely many polyhedral sets
		$\Theta_\nu \subseteq \R^r$ and affine mappings $v_\nu\colon\Theta_\nu\to\R^s$ such that 
		$C\cap \mathrm{proj}_{\R^r}(P) = C\cap (\cup_\nu \Theta_\nu),$ $(u, v_\nu(u))\in P$ 
		for every $u\in\Theta_\nu,$ and 
		\[
		\phi(u)
		=
		\min_{\{\nu:\, u \in\Theta_\nu\}} q(u, v_\nu(u))
		\]
		for every $u\in C\cap \mathrm{proj}_{\R^r}(P).$ Consequently, 
		\begin{eqnarray} \label{PT15}
			\inf\{q(u, v) : (u, v)\in P,\ u\in C\} = \min_{\{\nu:\,C\cap\Theta_\nu\ne\emptyset\}} \inf_{u\in C\cap\Theta_\nu} q(u, v_\nu(u)).
		\end{eqnarray} 
		Note that $u \mapsto q(u, v_\nu(u))$ is a quadratic
		polynomial, which is bounded below on $C\cap\Theta_\nu.$ By the assumption on $C$, for every $\nu$ such that $C\cap\Theta_\nu\ne\emptyset$, the problem
		$$\inf_{u\in C\cap\Theta_\nu} q(u, v_\nu(u))$$
		has an optimal solution. Since the number of polyhedral sets $\Theta_\nu$ is finite, the desired claim follows directly from \eqref{PT15}.
	\end{proof}

	\section{Proof of the main theorem}
	\label{sec:proof}
	
	We begin with the case where $\deg g\ge2$.
	By Lemma~\ref{lem:dec}, there exist an orthogonal decomposition $\R^n=U\oplus V$, a convex coercive polynomial $h\colon U\to\R$ and a vector $a\in V$ such that for all $u\in U$ and $v\in V$,
	\begin{equation}\label{eq:g-decomposition}
		g(u+v)=h(u)+\langle a,v\rangle.
	\end{equation}
	Using the decomposition $x=u+v$, the problem~\eqref{eq:original-problem} is equivalent to
	\begin{equation} \label{eq:decomposed-problem}
		\textrm{ minimize }  \widetilde  q(u, v) \textrm{ subject to } (u, v) \in \widetilde  P \textrm{ and } h(u) +\langle a,v\rangle \le 0,
	\end{equation}
	where
	\[
	\widetilde q(u,v):=q(u+v) \quad \textrm{ and } \quad \widetilde P:=\{(u,v)\in U\times V:u+v\in P\}.
	\]
	When $a = 0,$ the problem \eqref{eq:decomposed-problem} has an optimal solution due to the next proposition.
	\begin{proposition} \label{Proposition31}
		Let $P \subseteq \R^r \times \R^s$ be a polyhedron, let $h\colon\R^r\to\R$ be a continuous and coercive function, and let
		$q\colon\R^r\times\R^s\to\R$ be a quadratic polynomial.
		Then the optimal value of the problem
		\begin{equation}\label{eq:P1}\tag{P1}
			\textrm{ minimize }  q(u, v) \textrm{ subject to } (u, v) \in P \textrm{ and } h(u) \le 0
		\end{equation}
		(assumed to be finite) is attained.
	\end{proposition}
	
	\begin{proof}
		Since $h$ is continuous and coercive, the set
		$C:=\{u\in\R^r:h(u)\le0\}$
		is compact. Then the desired claim follows
		directly from Lemma~\ref{lem:pval-lift}.
	\end{proof}
	
	Suppose that $a\ne0$ and set $W:=V\cap a^\perp$.
	Every $v\in V$ can be written uniquely as
	\[
	v=-\frac{t}{\|a\|^2}a+w,
	\]
	where $t := -\langle a,v\rangle$ and $w\in W.$ Define
	\begin{eqnarray*}
		\widehat q(u,t,w) &:=& \widetilde q\left(u,-\frac{t}{\|a\|^2}a+w\right), \\
		\widehat P &:=& \left\{(u,t,w)\in U\times\R\times W: \left(u,-\frac{t}{\|a\|^2}a+w\right)\in\widetilde P\right\}.
	\end{eqnarray*}
	Then $\widehat q$ is a quadratic polynomial, $\widehat P$ is a polyhedron, and \eqref{eq:decomposed-problem} becomes
	\begin{equation}\label{eq:epigraph-model}
		\textrm{ minimize }  \widehat q(u, t, w) \textrm{ subject to } (u, t, w) \in \widehat P \textrm{ and } h(u) \le t.
	\end{equation}
	The existence of an optimal solution for this problem will be established in several steps. 
	
	\subsection{The polyhedral constraint involving only $u$}
	
	\begin{proposition} \label{Proposition32}
		Let $P \subseteq \R^r$ be a polyhedron, let $h\colon\R^r\to\R$ be a convex coercive polynomial, and let
		$q\colon\R^r\times\R\to\R$ be a quadratic polynomial.
		Then the optimal value of the problem
		\begin{equation} \label{Problem32}\tag{P2}
			\textrm{ minimize }  q(u, t) \textrm{ subject to } u \in P \textrm{ and } h(u) \le t
		\end{equation}
		(assumed to be finite) is attained.
	\end{proposition}
	
	We can write
	\begin{equation}\label{eq:vertical-quadratic}
		q(u, t) = \alpha t^2+\ell(u)t+q_2(u),
	\end{equation}
	where $\alpha\in\R$, $\ell\colon\R^r\to\R$ is affine, and $q_2\colon\R^r\to\R$ is quadratic.
	Since $(u,t)$ is feasible for every $u\in P$ and $t\ge h(u)$,
	the finiteness of the infimum in \eqref{Problem32} ensures that $\alpha \ge 0.$ We first consider the case where $\alpha > 0.$
	
	\begin{lemma} \label{Lemma31}
		Let $P\subseteq\R^r$ be a nonempty polyhedron, let
		$h\colon\R^r\to\R$ be a convex coercive polynomial, let $\alpha > 0,$ let
		$\ell\colon\R^r\to\R$ be affine, and let
		$q_2\colon\R^r\to\R$ be quadratic.
		Then the optimal value of the problem
		\begin{equation*}
			\textrm{ minimize }  q(u, t) := \alpha t^2+\ell(u)t+q_2(u) \textrm{ subject to } u \in P \textrm{ and } h(u) \le t
		\end{equation*}
		(assumed to be finite) is attained.
	\end{lemma}
	
	\begin{proof}
		For each $u \in \R^r,$ the corresponding  $\R\to\R,\; t\mapsto q(u, t),$ 
		is a convex quadratic polynomial, and so if $t \ge h(u)$ then 
		\begin{equation} \label{PT7?}
			q(u,t) \ge q(u,\tau(u)),
		\end{equation}
		where 
		$\tau(u):=\max\left\{h(u),-\frac{\ell(u)}{2\alpha}\right\}.$
		
		On the other hand, Lemma~\ref{lem:coerc}(ii) together with our assumptions ensures that
		$$h_\alpha \colon \R^r \to \R, \quad u \mapsto h(u) + \frac{\ell(u)}{2\alpha},$$ 
		is a convex coercive polynomial and satisfies
		$$\|u\|^2 = O(h_\alpha(u)) \quad \textrm{ as } \|u\| \to +\infty.$$
		In particular, for all $\|u\|$ sufficiently large, we have $\tau(u) = h(u),$ and hence
		\[
		q(u,\tau(u))
		=\alpha h(u)^2+\ell(u)h(u)+q_2(u)
		=\alpha h_\alpha(u)^2+q_2(u)-\frac{\ell(u)^2}{4\alpha}.
		\]
		Since the polynomial $u \mapsto q_2(u)-\ell(u)^2/(4\alpha)$ has degree at most two, it follows that
		\[
		q(u,\tau(u))\to+\infty \quad \textrm{ as } \|u\|\to+\infty.
		\]
		This, together with \eqref{PT7?}, gives us that
		\[
		q(u, t) \to +\infty \quad \textrm{ as } \|u\|\to+\infty \textrm{ with } h(u) \le t.
		\]
		On the other hand, when $u$ varies over a bounded set, we have
		\[
		q(u, t) \to +\infty \quad \textrm{ as } t \to +\infty.
		\]
		In combination we get that $q$ is coercive on the feasible set of the problem in question, which yields the desired claim.
	\end{proof}
	
	We next consider the case where $\alpha = 0.$ Since the optimal value of the problem \eqref{Problem32} is finite, we have $\ell(u)\ge0$ for all $u\in P.$
	With this observation, the existence of optimal solutions for \eqref{Problem32} is shown by the following result.
	
	\begin{lemma} \label{Lemma33}
		Let $P\subseteq\R^r$ be a nonempty polyhedron, let $h\colon\R^r\to\R$ be a convex coercive polynomial, let $\ell\colon\R^r\to\R$ be affine, and let $q_2\colon\R^r\to\R$ be a quadratic polynomial. Assume that $\ell(u)\ge0$ for all $u\in P$. If the polynomial
		$${f} \colon \R^r\to\R, \quad u\mapsto \ell(u)h(u)+q_2(u),$$
		is bounded below on $P$, then it attains its infimum there.
	\end{lemma}
	
	\begin{proof}
		There are two cases to be considered.
		
		\medskip
		\noindent
		{\em Case 1: the function $\ell$ is constant on $P$,
			with value $\vartheta$}. If $\vartheta = 0,$ then the desired claim is the classical Frank--Wolfe theorem. So suppose that  $\vartheta > 0,$ and put $E := \D_2(h)$ and $Y:=E^\perp$.
		If $E = \{0\},$ then we deduce from Lemma~\ref{lem:coerc}(i) that the function $\vartheta h + q_2$ is coercive, and hence attains its infimum on $P$.
		
		Suppose $E\ne\{0\}.$ By Lemma~\ref{lem:qdir}, there exist a positive definite self-adjoint linear mapping $H \colon E \to E,$ an affine mapping $\mu \colon Y \to E,$ and a convex polynomial $h_\perp \colon Y \to \R$ such that
		\begin{equation*}
			h(e+y) = \frac12\langle H(e-\mu(y)),e-\mu(y)\rangle+h_\perp(y) \quad \textrm{ for all } (e, y) \in E \times Y,
		\end{equation*}
		and
		\begin{equation*}
			\lim_{\|y\|\to+\infty} \frac{h_\perp(y)}{\|y\|^2} = +\infty.
		\end{equation*}
		Make the affine change of variables
		$u={e}+\mu(y)+y$ with $({e},y)\in E\times Y$, and define
		\[
		\widetilde P:=\{({e},y):{e}+\mu(y)+y\in P\},\quad
		\widetilde q_2({e},y):=\frac{\vartheta}{2}\langle H{e},{e}\rangle
		+q_2({e}+\mu(y)+y).
		\]
		Then $\widetilde P$ is a nonempty polyhedron, $\widetilde q_2$ is a quadratic polynomial, and 
		\[
		(\vartheta h+q_2)(u) = \widetilde q_2({e}, y) + \vartheta h_\perp(y).
		\]
		According to Lemma~\ref{lem:pval-growth}, $\widetilde q_2 + \vartheta h_\perp$ attains its infimum over $\widetilde P$ at some $(e_*, y_*).$ Clearly, the point ${e}_* + \mu(y_*) + y_*$ is a minimizer of $\vartheta h + q_2$ on $P,$ which proves the lemma in Case~1.
		
		\medskip
		\noindent
		{\em Case 2: the function $\ell$ is not constant on $P$.}
		Replacing $h$ and $q_2$ by $h + \omega$ and $q_2 - \omega \ell,$ respectively, with $\omega$ large enough, we may assume that $h > 0$ on $\R^r.$
		
		Let
		\[
		\vartheta := \min_{u\in P}\ell(u) \ge 0 \quad \textrm{ and } \quad P_\vartheta:=\{u\in P:\ell(u)= \vartheta\}.
		\]
		Then $P_\vartheta$ is a nonempty polyhedron: the affine function
		$\ell$ is bounded below on the nonempty polyhedron $P$ and therefore
		attains its minimum there.
		Applying Hoffman's error bound
		\cite{Hoffman1952} to the defining system of $P_\vartheta$,
		there exists $\kappa>0$ such that for every $u\in P$,
		\begin{equation}
			\label{eq:face-dist}
			\operatorname{dist}(u, P_\vartheta)
			\le
			\kappa\bigl(\ell(u)-\vartheta\bigr).
		\end{equation}
		
		Let $\{u_k\}\subseteq P$ be a minimizing sequence for ${f}.$
		If $\{u_k\}$ has a cluster point $u_* \in P,$ then by continuity,
		${f}(u_*)=\inf_{u\in P}{f}(u),$
		and the desired claim follows. Otherwise, the minimizing sequence has no bounded subsequence, so
		$\|u_k\|\to+\infty$.
		
		We show that $\{\ell(u_k)\}$ is bounded. Indeed, according to Lemma~\ref{lem:coerc}(ii), there exist $\sigma>0$ and $M>0$ such that for all $u\in\R^r$,
		\begin{equation}
			\label{eq:h-quadratic}
			h(u)\ge\sigma\|u\|^2-M.
		\end{equation}
		On the other hand, since $q_2$ is quadratic, there exists $C>0$ such that for all $u\in\R^r$,
		\[
		q_2(u)\ge-C(1+\|u\|^2).
		\]
		Therefore,
		\[
		{f}(u_k)\ge\ell(u_k)\bigl(\sigma\|u_k\|^2-M\bigr)-C(1+\|u_k\|^2).
		\]
		This, together with the facts that $\|u_k\|\to+\infty$ and ${f}(u_k) \to \inf_P f(u),$ implies that the sequence $\{\ell(u_k)\}$ is bounded.
		
		Let
		$s_k:=\ell(u_k)-\vartheta\ge0.$
		Then the sequence $\{s_k\}$ is bounded.
		By \eqref{eq:face-dist}, for each $k$, there exists $z_k\in P_\vartheta$ such that
		\begin{equation}
			\label{eq:near-face}
			\|z_k-u_k\|\le\kappa s_k.
		\end{equation}
		In particular, the sequence $\{\|z_k-u_k\|\}$ is bounded.
		
		We next show that ${f}(z_k)\le {f}(u_k)$ for all $k$ sufficiently large. Indeed, by Lemma~\ref{lem:coerc}(ii), as $\|u\|\to+\infty$,
		\[
		\|\nabla \ln h(u)\| = \frac{\|\nabla h(u)\|}{h(u)}\to0
		\]
		Since $\|u_k\|\to+\infty$ and $\{\|z_k-u_k\|\}$ is bounded, we have
		$\inf_{x\in[u_k,z_k]}\|x\|\to+\infty.$
		Hence
		\[
		\sup_{x\in[u_k,z_k]}
		\frac{\|\nabla h(x)\|}{h(x)}
		\to0.
		\]
		By the mean value theorem applied to $\ln h$, we get
		\[
		\left|
		\log\frac{h(z_k)}{h(u_k)}
		\right|
		\le
		\sup_{x\in[u_k,z_k]}
		\frac{\|\nabla h(x)\|}{h(x)}
		\|z_k-u_k\|
		\to0.
		\]
		Therefore, 
		$
		\frac{h(z_k)}{h(u_k)}\to1.
		$
		Consequently,
		$$\eta_k := \max \left \{\frac{h(z_k)}{h(u_k)}, 1 \right \} \sup_{x \in [u_k, z_k]} \frac{\|\nabla h(x)\|}{h(x)} \to 0.$$
		Using the inequality $|e^s-1|\le \max\{e^s,1\}|s|,$ we obtain
		\[
		\begin{aligned}
			|h(z_k)-h(u_k)|
			&=
			h(u_k)
			\left|
			\exp\left(
			\log\frac{h(z_k)}{h(u_k)}
			\right)-1
			\right|\\
			&\le
			h(u_k)\eta_k\|z_k-u_k\|\\
			&\le
			\kappa\eta_k s_kh(u_k),
		\end{aligned}
		\]
		where the last inequality follows from \eqref{eq:near-face}.
		Consequently, since
		$\ell(u_k)=\vartheta+s_k$ and $\ell(z_k)=\vartheta$, we have
		\begin{equation}
			\label{eq:prod-gain}
			\ell(u_k)h(u_k)-\ell(z_k)h(z_k)
			\ge
			(1-\vartheta\kappa\eta_k)s_kh(u_k).
		\end{equation}
		On the other hand, since $q_2$ is quadratic, $\nabla q_2$ is affine. Hence there exists a constant $C > 0$ such that for all $u\in\R^r$,
		\[
		\|\nabla q_2(u)\| \le C(1 + \|u\|).
		\]
		It follows that
		\[
		\begin{aligned}
			q_2(z_k) - q_2(u_k)
			&\le \int_0^1\|\nabla q_2(u_k + \tau (z_k - u_k))\|\,\|z_k - u_k\|\, d \tau\\
			&\le C\bigl(1+\|u_k\| + \|z_k - u_k\|\bigr)\|z_k - u_k\|.
		\end{aligned}
		\]
		By \eqref{eq:near-face} and the boundedness of $\{s_k\}$, after enlarging $C$ if necessary,
		\[
		q_2(z_k) - q_2(u_k) \le Cs_k(1+\|u_k\|).
		\]
		Combining this with \eqref{eq:prod-gain}, we obtain
		\begin{equation}
			\label{eq:F-gain}
			{f}(u_k)-{f}(z_k)\ge s_k\left[(1-\vartheta\kappa\eta_k)h(u_k)-C(1+\|u_k\|)
			\right].
		\end{equation}
		Since $\eta_k\to0$, it follows from \eqref{eq:h-quadratic} and $\|u_k\|\to+\infty$ that the expression in the bracket in \eqref{eq:F-gain} tends to $+\infty$.
		Thus, we have for all $k$ sufficiently large that
		${f}(z_k)\le {f}(u_k).$
		Since $z_k\in P_\vartheta,$ we have
		\[
		\inf_{u\in P_\vartheta} {f}(u)\le {f}(z_k)\le {f}(u_k)
		\]
		for all $k$ sufficiently large. Letting $k\to\infty$ and using the
		fact that $\{u_k\}$ is a minimizing sequence, we obtain
		\[
		\inf_{u\in P_\vartheta} {f}(u) \le \inf_{u\in P}{f}(u).
		\]
		The opposite inequality clearly holds because $P_\vartheta \subseteq P.$ Therefore,
		\[
		\inf_{u\in P_\vartheta}\{\vartheta h(u)+q_2(u)\} = \inf_{u\in P_\vartheta} {f}(u) = \inf_{u\in P}{f}(u).
		\]
		Applying Case~1 to the left hand problem, we get a point $u_* \in P_\vartheta$ such that
		\[
		\vartheta h(u_* ) + q_2(u_* ) = \inf_{u \in P_\vartheta}\{\vartheta h(u )+q_2(u)\}.
		\]
		Then certainly $u_*$ is a point that minimizes ${f}$ subject to $P,$ which proves the lemma in Case~2.
	\end{proof}
	
	We now may finish the proof of Proposition~\ref{Proposition32}.
	
	\begin{proof}[Proof of Proposition~\ref{Proposition32}]
		Let $q$ be given by \eqref{eq:vertical-quadratic}. As noted previously, $\alpha$ must be nonnegative. If $\alpha > 0,$ the required claim follows directly from Lemma~\ref{Lemma31}.
		
		Suppose now that $\alpha = 0.$ Then
		$q(u,t)=\ell(u)t+q_2(u).$
		Since $q$ is bounded below on the feasible set, we have $\ell(u) \ge 0$ for all $u \in P.$ Therefore, 
		$$\inf_{\substack{u\in P\\ t\ge h(u)}} q(u,t) = \inf_{u\in P}\{\ell(u)h(u)+q_2(u)\}.$$
		By Lemma~\ref{Lemma33}, the infimum on the right hand side is attained at some $u_*\in P.$ Clearly, the point $(u_*,h(u_*))$ is a minimizer of \eqref{Problem32}, which gives the desired claim.
	\end{proof}
	
	\subsection{The polyhedral constraint involving only $u$ and $t$}
	\begin{proposition} \label{Proposition33}
		Let $P \subseteq \R^r \times \R$ be a polyhedron, let $h\colon\R^r\to\R$ be a convex coercive polynomial, and let $q\colon\R^r\times\R\to\R$ be a quadratic polynomial. Then the optimal value of the problem
		\begin{equation}\label{eq:side}\tag{P3}
			\textrm{ minimize }  q(u, t) \textrm{ subject to } (u, t) \in P \textrm{ and } h(u) \le t
		\end{equation}
		(assumed to be finite) is attained.
	\end{proposition}
	
	\begin{proof}
		If $r = 0$, then the conclusion is trivial; so assume that $r\geq 1$.
		Write
		$$P=\{(u,t):\langle a_i,u\rangle+\gamma_i t\le b_i,\ i=1,\ldots,m\},$$
		and let $\Omega$ be the feasible set of the problem~\eqref{eq:side}.
		By assumption, $\Omega$ is nonempty and $q$ is bounded below on $\Omega$.
		
		Let $I_0 := \{i : \gamma_i = 0\}$ and $I_\pm := \{i : \pm \gamma_i > 0\}.$ For each $i \in I_\pm,$ define the affine function
		$$\rho_i \colon \mathbb{R}^r \to \mathbb{R}, \quad u \mapsto \frac{b_i-\langle a_i,u\rangle}{\gamma_i}.$$
		Since $h$ is a convex coercive polynomial, we deduce from Lemma~\ref{lem:coerc}(ii) that the function 
		$$ \R^r \to \R, \quad u \mapsto h(u) - \rho_i(u),$$ 
		is coercive. If $I_+$ contains an index $i,$ then $\Omega$ is compact because we have 
		\[
		h(u) \le t \le \rho_i(u) \quad \textrm{ for all } (u, t) \in \Omega.
		\]
		By the Weierstrass theorem, the desired claim follows.
		
		We may therefore assume that $I_+ = \emptyset.$ Define the continuous function
		\[
		\rho(u):=\max\bigl \{h(u), \rho_i(u) \textrm{ for } i \in I_- \bigr\}.
		\]
		Since the function $h-\rho_i$ is coercive, there exists $R>0$ such that $\rho(u) = h(u)$ whenever $\max_{j = 1, \ldots, r} |u_j| \ge R.$ 
		Let
		\[
		\Omega_R := \{(u,t) : \max_{j = 1, \ldots, r} |u_j| \le R, \quad \langle a_i, u \rangle \le b_i  \textrm{ for } i \in I_0, \quad \textrm{ and } \quad \rho(u) \le t\}
		\]
		and for $j = 1, \ldots, r,$ set
		\[
		\Omega_j^\pm :=\{(u,t) :   \pm u_j \ge R, \quad \langle a_i, u \rangle \le b_i \textrm{ for } i \in I_0,  \quad \textrm{ and } \quad h(u) \le t\}.
		\]
		By definition, then 
		$$\Omega = \Omega_R \cup  \bigcup_{j=1}^r (\Omega_j^+\cup\Omega_j^-).$$
		
		We first show that if $\Omega_R$ is nonempty, then $q$ attains its infimum on $\Omega_R.$ To do this, write
		$$q(u,t)=\alpha t^2+\ell(u)t+q_2(u),$$
		where $\alpha \in \R,$ $\ell$ is affine and $q_2$ is quadratic. The function $q$ is bounded below on the feasible set $\Omega,$ so it is also bounded below on $\Omega_R \subseteq \Omega.$ Hence $\alpha \ge 0,$ and if $\alpha = 0,$ then $\ell(u)\ge0$ whenever $u$ belongs to the set
		\begin{eqnarray*}
			K := \{u \in \R^r : \max_{j = 1, \ldots, r} |u_j| \le R \quad \textrm{ and } \quad \langle a_i, u \rangle \le b_i \textrm{ for } i \in I_0\}.
		\end{eqnarray*}
		Note that $K$ is nonempty (because $\Omega_R$ is nonempty) and compact. Furthermore, for each $u \in K,$ it is not hard to check that
		$$q(u, t) \ge q(u, \tau(u)) \quad \textrm{ whenever } t \ge \rho(u),$$
		where
		\[
		\tau(u):=
		\begin{cases}
			\max\{\rho(u),-\ell(u)/(2\alpha)\}& \textrm{ if } \alpha > 0,\\
			\rho(u)&\textrm{ if } \alpha=0.
		\end{cases}
		\]
		The function 
		$$\R^r \to \R, \quad u \mapsto q(u,\tau(u)),$$ 
		is continuous, and so attains its infimum on $K$ at some point ${u}_*.$
		Certainly $({u}_*, \tau({u}_*))$ is a minimizer of $q$ on $\Omega_R.$
		
		On the other hand, by Proposition~\ref{Proposition32}, $q$ attains its infimum on every nonempty $\Omega_j^\pm.$
		As $\Omega$ is a finite union of sets over which $q$ attains its infimum on each nonempty one, the desired claim follows.
	\end{proof}
	
	\subsection{The polyhedral constraint involving $u, t$ and $w$}
	\begin{proposition} \label{Proposition34}
		Let $P \subseteq \R^r \times \R \times \R^s$ be a polyhedron, let $h\colon\R^r\to\R$ be a convex coercive polynomial, and let
		$q\colon\R^r\times\R\times\R^s\to\R$ be a quadratic polynomial.
		Then the optimal value of the problem
		\begin{equation}\label{eq:epi1}\tag{P4}
			\textrm{ minimize }  q(u, t, w) \textrm{ subject to } (u, t, w) \in P \textrm{ and } h(u) \le t
		\end{equation}
		(assumed to be finite) is attained.
	\end{proposition}
	
	\begin{proof}
		Write $u' := (u, t) \in \R^r \times \R$ and let
		\[
		C
		:=
		\left\{
		(u,t)\in\R^r\times\R:
		h(u)\le t
		\right\}.
		\]
		For every polyhedron $\Theta\subseteq\R^r\times\R$, Proposition~\ref{Proposition33} ensures that every quadratic polynomial that is bounded below on a nonempty set $C\cap\Theta$ attains its infimum there. Applying Lemma~\ref{lem:pval-lift} now to the polyhedron 
		$P$, the set $C$, and the quadratic polynomial $(u', w) \mapsto q(u', w),$ we get the desired claim.
	\end{proof}
	
	We can now complete the proof of the Main Theorem.
	
	\begin{proof}[Proof of Main Theorem]
		If $g$ has degree at most one, the feasible set of \eqref{eq:original-problem} is a polyhedron, and the conclusion follows from the classical Frank--Wolfe theorem.
		
		Suppose now that $g$ has degree at least two. As discussed previously, if the vector $a$ in \eqref{eq:g-decomposition} is zero, then
		\eqref{eq:decomposed-problem} is of the form~\eqref{eq:P1}, whose infimum is attained by Proposition~\ref{Proposition31}.
		If the vector $a$ is nonzero, then the problem in question is equivalent to \eqref{eq:epigraph-model}, which is of the form~\eqref{eq:epi1}.
		The attainment of \eqref{eq:epi1} follows from Proposition~\ref{Proposition34},
		proved successively via the models~\eqref{Problem32} and~\eqref{eq:side}
		in Propositions~\ref{Proposition32} and~\ref{Proposition33}, respectively.
	\end{proof}
	
	\subsection*{Acknowledgments} 
	A part of this work was done while the third author was visiting the School of Mathematics, Jilin University, Changchun, China; he would like to thank this  institution for its hospitality and support.
	
	\subsection*{Data availability}  No data were generated or analyzed in this study.
	
	\subsection*{Declaration} No potential conflict of interest was reported by the authors. 
	
	\subsection*{Declaration of generative AI use}
	During the preparation of this manuscript, the first two authors used ChatGPT (OpenAI) to assist in exploring some proof strategies. The third author did not use AI tools. All mathematical arguments and proofs were carefully reviewed and verified by the authors, who take full responsibility for the content of this work.

	\bibliographystyle{abbrv}
	\bibliography{conjectureref-1}
	
\end{document}